\documentclass[11pt,twoside]{article}
\usepackage[margin=1.3in]{geometry}

\usepackage{latexsym,amsfonts,amsmath,amsthm,amssymb,makeidx}
\usepackage[title]{appendix}
\usepackage{CJK,CJKnumb,CJKulem,times,dsfont,ifthen,mathrsfs,latexsym,amsfonts,color}
\usepackage{amsmath,amsthm,makeidx,fontenc,amssymb,bm,graphicx,psfrag,listings, curves,extarrows}
\usepackage{cite}
\usepackage[colorlinks,citecolor=black,linkcolor=black]{hyperref}
\usepackage{cleveref} 
\usepackage{enumerate}

\let\oldbibliography\thebibliography
\renewcommand{\thebibliography}[1]{%
\oldbibliography{#1}%
\setlength{\itemsep}{0pt}%
}

\makeindex
\newtheorem{theorem}{Theorem}[section]
\newtheorem{lemma}[theorem]{Lemma} 

\newtheorem{definition}[theorem]{Definition}
\newtheorem{example}[theorem]{Example}
\newtheorem{corollary}[theorem]{Corollary}
\newtheorem{remark}{Remark}[section]

\newcommand{\R}{\mathbb R}

\newcommand{\bt}{\begin{theorem}}
\newcommand{\et}{\end{theorem}}
\newcommand{\bl}{\begin{lemma}}
\newcommand{\el}{\end{lemma}}
\newcommand{\bd}{\begin{definition}}
\newcommand{\ed}{\end{definition}}
\newcommand{\bc}{\begin{corollary}}
\newcommand{\ec}{\end{corollary}}
\newcommand{\bp}{\begin{proof}}
\newcommand{\ep}{\end{proof}}
\newcommand{\bx}{\begin{example}}
\newcommand{\ex}{\end{example}}
\newcommand{\bi}{\begin{exercise}}
\newcommand{\ei}{\end{exercise}}
\newcommand{\bo}{\begin{prop}}
\newcommand{\eo}{\end{prop}}
\newcommand{\br}{\begin{remark}}
\newcommand{\er}{\end{remark}}
\newcommand{\be}{\begin{equation}}
\newcommand{\ee}{\end{equation}}
\newcommand{\ba}{\begin{align}}
\newcommand{\ea}{\end{align}}
\newcommand{\bn}{\begin{enumerate}}
\newcommand{\en}{\end{enumerate}}
\newcommand{\bg}{\begin{align*}}
\newcommand{\bcs}{\begin{cases}}
\newcommand{\ecs}{\end{cases}}

\newcommand{\bean}{\begin{eqnarray*}}
\newcommand{\eean}{\end{eqnarray*}}

\newcommand{\norm}[1]{\left\|#1\right\|} 
\newcommand{\supp}{\operatorname{supp}}
\newcommand{\Om}{\mathbb R^n\setminus\{0\}}

\numberwithin{equation}{section} 

\begin{document} 
\title{\bf  Large singular solutions for the conformal scalar curvature equation} 

\author{Xusheng Du \and Hui Yang \and Ronghao Yang}    
\date{\today}
\maketitle 

\begin{center}
\begin{minipage}{130mm} 
\begin{center}{\bf Abstract}\end{center}
In this paper, we establish the existence of arbitrarily large singular solutions to the conformal scalar curvature equation 
\[
-\Delta u=K(x) u^\frac{n+2}{n-2} \quad\text{in } \mathbb R^n \setminus\{0\}, 
\] 
with positive $K\in C^1(\R^n)$, in dimension $n=5$. This resolves an open problem raised in Taliaferro (J. Funct. Anal. 2005). For $n \geq 6$, such solutions were constructed by Taliaferro, while for $n=3, 4$ no such solutions exist. More generally, we give a unified construction for the $Q$-curvature equation 
$(-\Delta)^m u=K(x)u^{(n+2m)/(n-2m)}$ in the borderline dimension $n=2m+3$, for every integer $m\ge1$.

\vskip0.10in


\vskip0.10in


\end{minipage}

\end{center} 

\vskip0.20in

\section{Introduction}
In this paper, we are interested in singular positive solutions of the following conformal scalar curvature equation 
\be\label{equ:scalar}
 -\Delta  u=K(x) u^{\frac{n+2}{n-2}} 
 \qquad\text{in } \mathbb R^n \setminus \{0\}, 
\ee
where $n\geq 3$ and $K$ is a positive function. This equation appears in the problem of finding a metric conformal to the flat metric $\delta_{ij}$ on $\mathbb{R}^n\setminus \{0\}$ such that $K(x)$ is the scalar curvature of the new metric $u^{4/(n-2)}\delta_{ij}$. The classical work of Schoen and Yau \cite{S,SY} has already indicated the importance of studying singular solutions to this equation. For $K \equiv 1$, the classification and asymptotics of singular positive solutions have been investigated in \cite{CGS,HLL21,KMPS}. Moreover, when $K$ is a nonconstant positive function, the asymptotics of solutions near the origin become more intricate. 
If only $K \in C(\mathbb R^n)$ is assumed, Taliaferro and Zhang \cite{TZ03} constructed singular solutions that can be arbitrarily large near the origin. Under certain regularity and flatness assumptions on $K$, Chen-Lin \cite{CL97,CL99,Lin00} and Taliaferro-Zhang\cite{TZ,Zhang} established the upper bound estimate  
\be\label{equ:upper}
u(x) \leq C |x|^{-\frac{n-2}{2}}  \quad  \text{near the origin}. 
\ee
In particular, for $n=3, 4$, it suffices to assume $K\in C^1$ to obtain estimate \eqref{equ:upper}. For higher dimensions $n\geq 5$, however, additional flatness conditions on 
$K$ are required.  A natural question is therefore whether estimate \eqref{equ:upper} still holds for  $n\geq 5$ under the mere assumption $K\in C^1$. For $n\ge5$, Leung \cite{Leung2003} constructed positive singular solutions with Lipschitz continuous $K$ for which \eqref{equ:upper} fails. For $n\geq 6$, Taliaferro \cite{T} constructed positive functions $K \in C^1(\mathbb R^n)$ such that \eqref{equ:scalar} admits a positive singular solution $u \in C^2(\mathbb R^n \setminus \{0\})$ satisfying 
\[
u(x) \neq O (\varphi(|x|)) ~~~~~~ \textmd{as} ~ |x| \to 0^+, 
\]
where $\varphi:(0,1) \to (0,\infty)$ may be an arbitrary given continuous function. This shows that no blow-up rate estimate holds near the singularity, and that such solutions can be arbitrarily large. For $n=5$, the existence of such arbitrarily large singular solutions was raised as an open problem in Taliaferro \cite{T}.

The higher-order counterpart is the conformal $Q$-curvature equation
\begin{equation}\label{equ:KR}
 (-\Delta)^m u=K(x)u^{\frac{n+2m}{n-2m}}
 \qquad\text{in }\R^n\setminus\{0\},
\end{equation}
where $m\ge2$ is an integer and $n>2m$. This equation prescribes the $Q$-curvature associated with the conformally covariant operator of order $2m$ for the metric $u^{4/(n-2m)}\delta_{ij}$ (see, e.g., Jin-Li-Xiong \cite{JLX}). A well-known difficulty of higher-order equations is the absence of a maximum principle. Recently, much progress has been made on the asymptotic behavior and existence of singular solutions to \eqref{equ:KR}; see \cite{AOJDE,AW,AWY,DY1,FK,HS,JX,JY,R}. For higher-order equations, the sign conditions
\begin{equation}\label{eq:intro-sign}
 (-\Delta)^j u\ge0,\qquad j=1,\ldots,m-1,
\end{equation}
play a crucial role in establishing local estimates near the origin, as shown by the recent counterexample of Wei, Yang and Yang \cite{WYY}. In particular, for dimensions $n=2m+1$ and $n=2m+2$, the results of Jin and Yang \cite{JY}, under these sign conditions and with positive $K\in C^1$, give
\[
 u(x)\le C|x|^{-\frac{n-2m}{2}}
 \qquad\text{near the origin}.
\]
For $n\ge2m+4$, Du and Yang \cite{DY2} constructed arbitrarily large singular solutions with positive $C^1$ coefficients and strictly positive intermediate Laplacians. The remaining dimension in this construction problem is $n=2m+3$. For $m=1$, it is precisely the five-dimensional problem above.

In this paper, we resolve the open problems left in \cite{DY2,T}. When $n=2m+3$, we construct $K\in C^1(\mathbb R^n)$ such that Eq. \eqref{equ:KR} admits arbitrarily large singular solutions. More precisely, we have the following result.    
\begin{theorem}\label{thm:larg}
Suppose that  $m\geq 1$ is an integer and $n =  2m +3$.  Let $k:\R^n \to \R$ be a $C^1$ function which is bounded between two positive constants and satisfies $\nabla k(0) = 0$. Let $\varepsilon$ be a positive number and $\varphi:(0,1) \to (0,\infty)$ be a continuous function. Then there exists a $C^1$ positive function $K:\R^n \to \R$ satisfying $ \nabla K(0) = 0$,  $K(0) = k(0)$,  $K(x) = k(x)$ for $|x| \geq \varepsilon$ and 
\begin{equation} \label{eq:approximation}
\|K - k\|_{C^1(\R^n)} < \varepsilon
\end{equation}
such that Eq. \eqref{equ:KR}  has a positive solution $u\in C^{2m}(\Om)$ satisfying
\begin{equation}\label{uneqphi}
u(x) \neq O (\varphi(|x|)) ~~~~~~ \textmd{as} ~ |x| \to 0^+ 
\end{equation}
and 
\begin{equation}\label{ubehainf}
u(x) = O (|x|^{2m-n}) ~~~~~~ \textmd{as} ~ |x| \to \infty. 
\end{equation}
If \(m\ge2\), then additionally 
\begin{equation}\label{eq:lower-positivity}
 (-\Delta)^s u > 0 ~~~~~~ \textmd{in} ~ \Om,  ~~~  s = 1, 2, \dots, m-1. 
\end{equation} 
\end{theorem}

While retaining Taliaferro's bubble-superposition framework \cite{DY2,T},
the proof of Theorem \ref{thm:larg} replaces the second-order sub- and
supersolution method with monotone iteration based on positive Riesz
potentials. The key innovation is to exploit the spatial decay of the
truncated density
\[
g_i=\mathbf{1}_{B_{\rho_i}(a_i)}
       \min\{M_i,b_i^{p-1}\},
\qquad
p=\frac{n+2m}{n-2m},
\qquad
M_i=\lambda_i^{-4m/3},
\]
rather than merely its truncation height \(M_i\). Here \(b_i\) is a
standard bubble centered at \(a_i\) with scale \(\lambda_i\), and
\(\mathbf{1}_{B_{\rho_i}(a_i)}\) is the indicator of a localization ball;
these balls are chosen to be pairwise disjoint, with \(a_i\to0\).
Combined with a localized analysis of the coefficient defect
\(d=h-\mathcal{K}\), where \(h\) is a modified version of the normalized coefficient \(k/k(0)\) and \(\mathcal{K}\) is the constructed coefficient before rescaling, this
yields
\[
\|I_{2m}g_i\|_{L^\infty(\mathbb{R}^n)}
   \lesssim \lambda_i^{m/3},
\qquad
\|\nabla d_i\|_{L^\infty(\mathbb{R}^n)}
   \lesssim \lambda_i^{1/6}.
\]
Here \(I_{2m}\) denotes the Riesz potential of order \(2m\) and \(d_i\)
is the zero extension of \(d\) restricted to the bubble core
\(B_{\rho_i/2}(a_i)\). These positive powers, together with the
localization of the defects and the choice \(\lambda_i\to0\), allow the
resulting coefficient to extend across the origin as a \(C^1\) function
in the borderline dimension \(n=2m+3\), overcoming the dimensional
obstruction in Taliaferro's estimates when \(m=1\) and \(n=5\).

Throughout the paper, $B_r(x_0)$ denotes the open ball in $\R^n$  centered at $x_0$ with radius $r$, and $B_r$ denotes the open ball centered at the
origin with radius $r$. 

\section{Construction of large singular solutions}\label{Construction}
\begin{proof}[Proof of Theorem \ref{thm:larg}]  Throughout the proof, \(m\ge1\) is fixed, \(n=2m+3\) and \(p=\frac{n+2m}{n-2m}\). 
Constants may depend on \(m\) and on explicitly fixed background data, but not on bubble indices or bubble scales. The construction has three main components: a superposition of narrow bubbles, a nonnegative potential
correction, and a small coefficient defect. We first establish the estimates needed for these components, then choose the parameters and assemble the solution.

\medskip
\noindent
\textbf{Step 1. Normalize the coefficient and record the potential identities.}  Set 
\[
 c=k(0)>0,
 \quad
 h_0(x)=\frac{k(x)}{c},
 \quad
 \eta=\frac{\varepsilon}{2c}.
\]
Then $h_0(0)=1$ and $\nabla h_0(0)=0$. 
Choose \(\theta\in C_c^\infty(B_2)\) such that $0\le\theta\le1$ and  $\theta=1$ on $B_1$. For a sufficiently small number $0<\delta<\min\{\varepsilon/4,1/4\}$,  
define
\[
 h(x)=h_0(x)+\theta(x/\delta)(1-h_0(x)).
\]
Then $h=1$ on $B_\delta$, $h=h_0$ on $\R^n\setminus B_{2\delta}$ and 
\begin{equation}\label{eq:flattening} 
 \norm{h-h_0}_{C^1(\R^n)} < \eta.
\end{equation} 
Indeed, if
\[
 \omega(r)=\sup_{|x|\le r}|\nabla h_0(x)|,
\]
then \(\omega(r)\to0\) as \(r\to0\), and
\[
 |h_0(x)-1|\le |x|\omega(2\delta), 
 \quad |x|\le2\delta. 
\] 
The product rule therefore gives
\[
 \norm{h-h_0}_{C^1(\R^n)}
 \le C(1+\delta)\omega(2\delta) \to 0.
\]
Since \(h\) is a convex combination of \(h_0\) and \(1\),
\[
 0<h_*:=\inf_{\R^n}h
 \le h^*:=\sup_{\R^n}h<\infty.
\] 
It is enough to construct positive functions $\mathcal K\in C^1(\R^n)$ and $ v\in C^{2m}(\Om)$ such that
\begin{equation}\label{eq:normalized-goal} 
 \begin{gathered}
 (-\Delta)^m v=\mathcal K v^p,\\
 \mathcal K(0)=1,
 \quad
 \nabla\mathcal K(0)=0,\\
 \mathcal K=h\quad\text{on }\R^n\setminus B_\delta,
 \quad
 \norm{\mathcal K-h}_{C^1(\R^n)}<\eta,
 \end{gathered}
\end{equation}
together with the asserted peak, decay, and sign properties.

For \(0<\alpha<n\), define
\[
 \I_\alpha f(x)
 =
 c_{n,\alpha}
 \int_{\R^n}|x-y|^{\alpha-n}f(y)\,dy,
 \quad
 c_{n,\alpha}
 =
 \frac{\Gamma((n-\alpha)/2)}
 {2^\alpha\pi^{n/2}\Gamma(\alpha/2)}.
\]
Let $ \Phi_m(x)=c_{n,2m}|x|^{-3}$ be a positive fundamental solution of \((-\Delta)^m\).  
Set
\[
 B_{\lambda,a}(x)
 =
 A_{n,m}
 \left(
 \frac{\lambda}{\lambda^2+|x-a|^2}
 \right)^{3/2}, 
\]
where 
\[
 A_{n,m}
 =
 \left(
 2^{2m}
 \frac{\Gamma((n+2m)/2)}
 {\Gamma((n-2m)/2)}
 \right)^{1/(p-1)}. 
\]
Then it is well-known that 
\begin{equation}\label{eq:bubble-equation}
 (-\Delta)^mB_{\lambda,a}=B_{\lambda,a}^p.
\end{equation}
We also have
\begin{equation}\label{eq:bubble-potential}
 B_{\lambda,a}=\I_{2m}(B_{\lambda,a}^p).
\end{equation}
In particular, for \(1\le j<m\),
\begin{equation}\label{eq:bubble-sign}
 (-\Delta)^jB_{\lambda,a}
 =
 \I_{2m-2j}(B_{\lambda,a}^p)>0.
\end{equation}
We shall also use
\begin{equation}\label{eq:bubble-gradient}
 |\nabla B_{\lambda,a}|
 \le C\lambda^{-1/2}B_{\lambda,a}^{4/3}.
\end{equation}
Indeed, with \(r=|x-a|\),
\[
 |\nabla B_{\lambda,a}|
 =
 3A_{n,m}
 \frac{\lambda^{3/2}r}{(\lambda^2+r^2)^{5/2}},
\]
whereas
\[
 \lambda^{-1/2}B_{\lambda,a}^{4/3}
 =
 A_{n,m}^{4/3}
 \frac{\lambda^{3/2}}{(\lambda^2+r^2)^2},
\]
and \(r\le(\lambda^2+r^2)^{1/2}\).

Finally, write \(B=B_{1,0}\).
Fix \(\tau_{\max}>0\), depending only on \(m\), such that
\[
 \tau_{\max}\le1 
 \quad  \text{and}   \quad
 \tau_{\max}\norm{B}_\infty\le1.
\]
For any \(0<\tau\le\tau_{\max}\), the function \(q=\tau B\)
satisfies
\begin{equation}\label{eq:q-properties}
 0<q\le1,
 \quad
 q(x)\asymp\tau(1+|x|)^{-3},
 \quad
 \I_{2m}(q^p)=\tau^{p-1}q.
\end{equation}
The value of \(\tau\) will be fixed in Step~4.

\medskip
\noindent
\textbf{Step 2. Establish the effective-density and weighted potential estimates.} 
Let \(0<\lambda<1\), \(0<\rho\le1\), and \(a\in\R^n\).
Set
\[
 M_\lambda=\lambda^{-4m/3}
\quad  \text{and}   \quad
 \sigma=\lambda^{5/6}. 
\]
Define
\[
 g(x)
 =
 \mathbf1_{B_\rho(a)}(x)
 \min\{M_\lambda,B_{\lambda,a}(x)^{p-1}\}.
\]
We claim that
\begin{equation}\label{eq:density-estimates}
 \norm{\I_{2m}g}_\infty\le C\lambda^{m/3} 
\quad  \text{and}   \quad
 \norm{g}_1\le C\rho^3\lambda^{m/3}
 \le C\lambda^{m/3}.
\end{equation} 
Since
\[
 B_{\lambda,a}(x)^{p-1}
 =
 C\frac{\lambda^{2m}}
 {(\lambda^2+|x-a|^2)^{2m}},
 \quad
 M_\lambda\sigma^{4m}=\lambda^{2m},
\]
we have
\begin{equation}\label{eq:density-envelope}
 g(x)\le
 CM_\lambda
 \min\left\{
 1,\left(\frac{\sigma}{|x-a|}\right)^{4m}
 \right\}.
\end{equation}
The function \(g\) is nonnegative and radially nonincreasing
about \(a\), so
\begin{equation}\label{eq:center-maximum}
 \I_{2m}g(x)\le\I_{2m}g(a).
\end{equation}
Here is a direct justification.
The layer-cake representations of \(g\) and \(|\cdot|^{-3}\)
express their convolution as an integral of volumes of
intersections of two balls.
For any prescribed radii, the intersection volume is at most
the volume of the smaller ball, and this upper bound is attained
when the balls are concentric.
Tonelli's theorem gives \eqref{eq:center-maximum}. 
Using \eqref{eq:density-envelope} at the center, we obtain
\begin{align*}
 \I_{2m}g(a)
 &\le
 CM_\lambda
 \left(
 \int_0^\sigma r^{n-4}\,dr
 +
 \sigma^{4m}
 \int_\sigma^\infty r^{n-4-4m}\,dr
 \right)\\
 &=
 CM_\lambda
 \left(
 \int_0^\sigma r^{2m-1}\,dr
 +
 \sigma^{4m}
 \int_\sigma^\infty r^{-2m-1}\,dr
 \right)\\
 &\le CM_\lambda\sigma^{2m}
 =C\lambda^{m/3}.
\end{align*}
Both integrals converge for every \(m\ge1\).
Furthermore,
\[
 \I_{2m}g(a)
 =
 c_{n,2m}
 \int_{B_\rho(a)}|a-y|^{-3}g(y)\,dy
 \ge c_{n,2m}\rho^{-3}\norm{g}_1,
\]
which proves the mass bound in \eqref{eq:density-estimates}.

The crucial point is that only the central-potential integral
is extended to infinity.
No global mass estimate for the untruncated envelope is used,
and no condition \(n<4m\) is needed.

\noindent
\textit{A weighted consequence.}
Suppose \(g_i\) are densities of the preceding form, with scales
\(\lambda_i\), such that
\[
 \supp g_i\subset B_1 
\quad  \text{and}   \quad 
 \sum_i\lambda_i^{m/3}<\infty.
\]
Then there is a constant \(C_{\mathrm w}\), depending only on
\(m\), such that for every \(q=\tau B\) as in Step~1,
\begin{equation}\label{eq:weighted}
 \I_{2m}\left(\sum_i g_i\right)(x)
 \le
 \frac{C_{\mathrm w}}{\tau}
 \left(\sum_i\lambda_i^{m/3}\right)q(x).
\end{equation}
Indeed, on \(B_2\), the first estimate in
\eqref{eq:density-estimates} and \(q\ge c\tau\) give
\[
 \sum_i\I_{2m}g_i
 \le C\sum_i\lambda_i^{m/3}
 \le
 \frac C\tau
 \left(\sum_i\lambda_i^{m/3}\right)q.
\]
For \(|x|\ge2\), the support condition and the mass bound imply
\[
 \I_{2m}g_i(x)
 \le C|x|^{-3}\norm{g_i}_1
 \le C|x|^{-3}\lambda_i^{m/3}.
\]
Now use \(q(x)\ge c\tau|x|^{-3}\).
Tonelli's theorem identifies the potential of the sum with the
sum of the potentials.
The same mass bound also gives
\begin{equation}\label{eq:density-sum-L1}
 \sum_i g_i\in L^1(\R^n).
\end{equation}

\noindent
\textbf{Step 3. Derive a scale-uniform local estimate for the coefficient defect.} 
Fix a function \(f\in C^\infty([0,\infty))\) such that
\begin{equation}\label{eq:f-properties}
 \begin{gathered}
 f(t)=t\quad(0\le t\le1),
 \quad
 f(t)=2\quad(t\ge3),\\
 0\le f'(t)\le1,
 \quad 
 0\le f(t)\le\min\{t,2\}.
 \end{gathered}
\end{equation}
Such a function is obtained by integrating a smooth 
nonincreasing function that equals \(1\) on \([0,1]\),
equals \(0\) on \([3,\infty)\), and has integral \(1\)
over \([1,3]\). 
Choose and fix
\[
 L_0\ge\max\{1,2^ph^*\}.
\]
For \(q=\tau B\) and \(0<\tau\le\tau_{\max}\), put
\[
 M_0=L_0q^p.
\]
We now establish an estimate whose constants are independent
of \(\tau\), the center, and the bubble scale. 
Consider
\[
 b=B_{\lambda,a},
 \quad
 M_\lambda=\lambda^{-4m/3},
 \quad
 \sigma=\lambda^{5/6},
\]
where \(0<\lambda<1\).
Let \(\rho>0\) satisfy \(\sigma<\rho/4\), and write
\[
 C_a=B_{\rho/2}(a).
\]
Suppose that \(G\in L^1(\R^n)\) is nonnegative and
\begin{equation}\label{eq:local-correction-assumptions}
 z=\I_{2m}G,
 \quad
 0\le z\le q,
 \quad
 G\le2(M_0+M_\lambda)
~~\text{on }B_\rho(a).
\end{equation}
Suppose also that \(r,E\in C^1(C_a)\) satisfy
\begin{equation}\label{eq:local-background-assumptions}
 0\le r\le q,
 \quad
 |\nabla r|\le1,
 \quad
 0\le E\le1,
 \quad
 |\nabla E|\le p.
\end{equation}
Define on \(C_a\)
\[
 t=z+r,
 \quad
 v=b+t,
 \quad
 D=(b+t)^p-b^p-E,
\]
and assume \(D\ge0\).
Finally, let
\[
 M=M_0+M_\lambda 
\quad  \text{and}   \quad 
 d=\frac{D-Mf(D/M)}{v^p}.
\] 
We will prove that there exist
\[
 \lambda_*\in(0,1),
 \qquad
 C_{\mathrm d}>0,
\]
depending only on \(m,L_0,f\), such that whenever
\(0<\lambda<\lambda_*\),
\begin{equation}\label{eq:local-defect-estimate}
 d\ge0,
 \qquad
 \norm{d}_{L^\infty(C_a)}\le C_{\mathrm d}\lambda,
 \qquad
 \norm{\nabla d}_{L^\infty(C_a)}
 \le C_{\mathrm d}\lambda^{1/6}.
\end{equation}

The local bound on \(G\) shows that
\(z\in C^1(C_a)\), hence \(d\in C^1(C_a)\).
Also \(d\ge0\), because \(f(s)\le s\).
Since \(\tau\le\tau_{\max}\),
\[
 \norm{M_0}_\infty+\norm{\nabla M_0}_\infty\le C.
\]

\noindent
\textit{The bubble is high wherever the defect is nonzero.}
We have \(0\le t\le2q\le2\), and therefore
\[
 D\le(b+t)^p-b^p\le C(1+b^{p-1}).
\]
If \(d>0\), then \(D>M\), since \(f(s)=s\) for \(s\le1\).
Thus
\[
 \lambda^{-4m/3}<C(1+b^{p-1}).
\]
Because \(p-1=4m/3\), a sufficiently small uniform choice of
\(\lambda_*\) gives
\begin{equation}\label{eq:defect-height}
 b\ge c\lambda^{-1}\ge1
 \quad\text{on }\{d>0\}\cap C_a.
\end{equation}
On this set,
\[
 D\le Cb^{p-1},
 \quad
 b\le v\le b+2\le3b.
\]
Consequently,
\[
 0\le d\le Dv^{-p}\le Cb^{-1}\le C\lambda.
\]
The same upper bound is immediate where \(d=0\).

\noindent
\textit{Gradient of the potential correction.}
For \(x\in C_a\), the ball \(B_\sigma(x)\) lies in \(B_\rho(a)\).
Since \(M_\lambda\ge1\), the local cap in
\eqref{eq:local-correction-assumptions} gives
\[
 G\le CM_\lambda\quad\text{on }B_\sigma(x).
\]
Splitting the differentiated potential at distance \(\sigma\),
we obtain
\begin{align*}
 |\nabla z(x)|
 &\le
 CM_\lambda
 \int_{|x-y|<\sigma}|x-y|^{-4}\,dy +
 C\sigma^{-1}
 \int_{|x-y|\ge\sigma}|x-y|^{-3}G(y)\,dy\\
 &\le
 CM_\lambda\sigma^{2m-1}
 +C\sigma^{-1}z(x).
\end{align*}
Since
\[
 M_\lambda\sigma^{2m}=\lambda^{m/3}\le1,
 \quad z\le1,
\]
it follows that
\begin{equation}\label{eq:local-z-gradient}
 |\nabla z|\le C\lambda^{-5/6},
 \quad
 |\nabla t|\le C(1+\lambda^{-5/6})
~~ \text{on }C_a.
\end{equation} 

\noindent
\textit{Gradient of the defect.}
Write
\[
 Q=D-Mf(D/M),
 \quad 
 d=Qv^{-p}.
\]
Since \(\nabla M=\nabla M_0\),
\begin{equation}\label{eq:Q-gradient}
 \nabla Q
 =
 \bigl(1-f'(D/M)\bigr)\nabla D
 -
 \bigl(f(D/M)-(D/M)f'(D/M)\bigr)\nabla M_0.
\end{equation}
Both scalar coefficients are uniformly bounded.
For the second coefficient, use compactness on \([0,3]\)
and \(f=2\), \(f'=0\) on \([3,\infty)\).

On \(\{d>0\}\cap C_a\), we have \(b\ge1\), \(t\le2\), and
\(p>2\). Hence
\[
 |(b+t)^{p-1}-b^{p-1}|\le Cb^{p-2},
\]
which gives
\[
 |\nabla D|
 \le
 Cb^{p-2}|\nabla b|
 +Cb^{p-1}|\nabla t|
 +C.
\]
Combining this with \eqref{eq:Q-gradient},
\(0\le Q\le D\le Cb^{p-1}\), and \(b\le v\le3b\), we find
\[
 |\nabla d|
 \le
 C\left(
 \frac{|\nabla b|}{b^2}
 +
 \frac{1+|\nabla t|}{b}
 \right).
\]
Using \eqref{eq:bubble-gradient},
\eqref{eq:defect-height}, and \eqref{eq:local-z-gradient},
we conclude that
\begin{align*}
 |\nabla d|
 &\le
 C\left(
 \lambda^{-1/2}b^{-2/3}
 +\lambda(1+\lambda^{-5/6})
 \right)\\
 &\le
 C\left(
 \lambda^{1/6}+\lambda+\lambda^{1/6}
 \right)
 \le C\lambda^{1/6}.
\end{align*}
At every point where \(d=0\), its gradient vanishes because
\(d\ge0\) and \(d\in C^1(C_a)\).
Thus the estimate holds throughout \(C_a\), proving
\eqref{eq:local-defect-estimate}.

We now fix one pair of constants \(\lambda_*,C_{\mathrm d}\)
for which \eqref{eq:local-defect-estimate} holds.
These constants are fixed before any bubble scale is chosen.

\medskip
\noindent
\textbf{Step 4. Choose the geometry, the small parameters, and the bubbles}

\noindent
\textit{Centers and disjoint balls.}
There is a constant \(L\ge1\), depending only on \(m\), such that
bubbles with a common scale and centers in \(B_{\delta/2}\)
satisfy
\[
 \max_{1\le j\le N}B_{\lambda_0,a_j}(x)
 \le
 L\min_{1\le j\le N}B_{\lambda_0,a_j}(x), 
 \quad |x|\ge\delta.
\]
Indeed,
\[
 |x|/2\le|x-a_j|\le3|x|/2,
\]
so the ratio of any two denominators is at most \(9\). 
Choose \(N\) so large that
\begin{equation}\label{eq:N-choice}
 L^pN^{1-p}\le h_*/4.
\end{equation}
Choose distinct auxiliary centers
\[
 a_1,\ldots,a_N
 \in B_{\delta/2}\setminus\overline{B_{\delta/4}},
\]
and further distinct centers
\[
 a_i\in B_{\delta/8}\setminus\{0\},
 \quad i>N,
 \quad a_i \to 0.
\]
Choose radii \(\rho_i>0\) so that the closed balls
\[
 \overline{B_{\rho_i}(a_i)}
 \subset B_\delta\setminus\{0\}
\]
are pairwise disjoint and locally finite in \(\Om\), with
\[
 \rho_i<|a_i|/4.
\]
This is possible because the centers have no accumulation point
other than \(0\).
In particular, the balls lie in \(B_1\), and \(\rho_i<1\). 
Fix positive numbers \(\eta_i\) such that
\[
 \sum_i\eta_i\le1.
\]

\noindent
\textit{Independent small parameters.}
Choose \(a_p\ge1\) such that
\begin{equation}\label{eq:power-difference}
 (b+t)^p-b^p
 \le a_p(b^{p-1}t+t^p), ~~ \forall ~b, t \ge0.
\end{equation}
Set
\[
 C_0=2^pa_p+2L_0+2^ph^* 
 \quad  \text{and}  \quad
 C_1=2a_p+2.
\]
Choose \(0<\tau\le\tau_{\max}\) so small that
\begin{equation}\label{eq:tau-choice}
 C_0\tau^{p-1}\le\frac14,
\end{equation}
and henceforth fix
\[
 q=\tau B.
\]
Next choose \(\beta>0\) such that
\begin{equation}\label{eq:beta-choice}
 \frac{C_1C_{\mathrm w}\beta}{\tau}\le\frac14.
\end{equation}
Finally, choose
\begin{equation}\label{eq:Lambda-choice}
 0<\Lambda<\min\{1,\delta,\lambda_*\}
\end{equation}
so small that
\begin{equation}\label{eq:Lambda-defect}
 C_{\mathrm d}(\Lambda+\Lambda^{1/6})<\eta.
\end{equation}

\noindent
\textit{Bubble scales.} We choose
\[
 \lambda_1=\cdots=\lambda_N=\lambda_0,
 \quad
 0<\lambda_i<\Lambda,
\]
and write 
\[
 b_i=B_{\lambda_i,a_i},
 \quad
 W=\sum_i b_i,
 \quad
 S=\sum_i b_i^p.
\]
The scales will satisfy  
\begin{align}
 b_i(x) \le\eta_iq(x), \quad  
 |\nabla b_i(x)| \le\eta_i ~~\text{if }x\notin B_{\rho_i/4}(a_i), 
 \label{eq:tails}\\
 \lambda_i^{5/6}  <\rho_i/4,
 \label{eq:sigma-condition}\\
 \sum_i\bigl(\lambda_i^{m/3}+\lambda_i^{3/2}\bigr) <\beta,
 \label{eq:budget}\\
 b_i(a_i) \ge i\bigl(1+\varphi(|a_i|)\bigr), ~~\forall~  i>N.
 \label{eq:peaks}
\end{align}
With $A=\sum_{j=1}^N b_j$, we also require
\begin{equation}\label{eq:exterior-tail}
 \sum_{i>N}b_i^p
 \le\frac{h_*}{4}A^p
 \quad \text{on }\R^n\setminus B_\delta.
\end{equation} 
All these conditions are compatible.
For each fixed \(a_i,\rho_i\), the explicit bubble formula gives
\[
 \sup_{x\notin B_{\rho_i/4}(a_i)}
 \frac{B_{\lambda,a_i}(x)}{q(x)}
 \to 0
 \qquad\text{as }\lambda\downarrow0,
\]
and
\[
 \sup_{x\notin B_{\rho_i/4}(a_i)}
 |\nabla B_{\lambda,a_i}(x)|
 \to 0. 
\]
For the first limit, the ratio is bounded by a constant depending
on \(a_i,\rho_i,\tau\), times \(\lambda^{3/2}\).
This bound also covers infinity, because both functions have
\(|x|^{-3}\) tails.

Choose the common scale \(\lambda_0<\Lambda\) sufficiently small
to satisfy \eqref{eq:tails} and \eqref{eq:sigma-condition}
for \(1\le i\le N\), and
\[
 N\bigl(\lambda_0^{m/3}+\lambda_0^{3/2}\bigr)<\beta/2.
\]
After fixing \(\lambda_0\), we have, for \(|x|\ge\delta\),
\[
 A(x)\ge cN\lambda_0^{3/2}|x|^{-3},
 \qquad
 b_i(x)\le C\lambda_i^{3/2}|x|^{-3}, ~~i>N. 
\]
Thus each remaining \(\lambda_i\) can be chosen sufficiently
small that
\[
 b_i^p
 \le
 \frac{h_*}{4}2^{-(i-N)}A^p
 \quad\text{on }\R^n\setminus B_\delta
\]
and
\[
 \lambda_i^{m/3}+\lambda_i^{3/2}
 <\beta\,2^{-(i-N)-1}.
\]
The tail and radius requirements also hold for all sufficiently
small scales, while
\[
 b_i(a_i)=A_{n,m}\lambda_i^{-3/2} \to \infty
\]
ensures \eqref{eq:peaks}.
Summing the individual bounds proves
\eqref{eq:budget} and \eqref{eq:exterior-tail}.

This choice is noncircular:
the constants in Steps~2 and~3 were fixed first, followed by
\(\tau,\beta,\Lambda\), then \(\lambda_0\), and finally the
remaining scales.

\noindent
\textit{Convergence and tail bounds.}
The budget implies \(\lambda_i\to0\).
On each compact subset of \(\Om\), all sufficiently late centers
are uniformly separated from that compact set.
For every derivative order \(\ell\), the corresponding terms
satisfy
\[
 |\nabla^\ell b_i|\le C_\ell\lambda_i^{3/2} 
 \quad \text{and}  \quad
 |\nabla^\ell(b_i^p)|\le C_\ell\lambda_i^{3p/2},
\]
where the constants may depend on the compact set.
Since \(\lambda_i<1\), \eqref{eq:budget} gives convergence of both
series with all derivatives locally in \(\Om\).
Hence, $W, S\in C^\infty(\Om)$ and 
\begin{equation}\label{eq:WS}
 (-\Delta)^m W=S.
\end{equation} 
The tail estimates and disjointness imply
\begin{equation}\label{eq:W-outside}
 W\le q
 \quad \text{outside }
 \bigcup_iB_{\rho_i/4}(a_i),
\end{equation}
and, on each \(B_{\rho_i}(a_i)\),
\begin{equation}\label{eq:other-bubbles}
 \sum_{j\ne i}b_j\le q,
 \quad 
 \sum_{j\ne i}|\nabla b_j|\le1.
\end{equation}

\medskip
\noindent
\textbf{Step 5. Truncate the residual and construct the potential correction.}
For \(x\in\Om\) and \(s\ge0\), define
\[
 D(x,s)=h(x)(W(x)+s)^p-S(x).
\]

\noindent
\textit{Positivity of the residual.}
We first show that
\begin{equation}\label{eq:D-positive}
 D(x,s)\ge0 
\quad \text{for } x \in\Om,\ s\ge0.  
\end{equation}
On \(B_\delta\setminus\{0\}\), we have \(h=1\), and
\[
 S=\sum_i b_i^p\le\left(\sum_i b_i\right)^p=W^p.
\]
For \(|x|\ge\delta\), comparability of the auxiliary bubbles,
\eqref{eq:N-choice}, and \eqref{eq:exterior-tail} give
\[
 \sum_{j=1}^N b_j^p
 \le L^pN^{1-p}A^p
 \le\frac{h_*}{4}A^p,
\]
and therefore
\[
 S\le\frac{h_*}{2}A^p\le hW^p.
\]
This proves \eqref{eq:D-positive}.

\noindent
\textit{The truncated residual.}
Choose cutoffs
\[
 \chi_i\in C_c^\infty(B_{\rho_i}(a_i)),
 \quad
 0\le\chi_i\le1,
 \quad
 \chi_i=1 ~~ \text{on }B_{\rho_i/2}(a_i).
\]
Set
\[
 M_i=\lambda_i^{-4m/3},
 \quad
 \sigma_i=\lambda_i^{5/6},
 \quad
 M_0=L_0q^p,
\]
and define 
\[
 M=M_0+\sum_iM_i\chi_i
 \quad \text{on }\Om.
\] 
This is a positive smooth function on \(\Om\), since the sum is
locally finite. Define
\begin{equation}\label{eq:F-definition}
 F(x,s)=M(x)f\left(\frac{D(x,s)}{M(x)}\right).
\end{equation}
Then \(F\) is locally \(C^1\) in its arguments and
\begin{equation}\label{eq:F-bounds}
 0\le F(x,s)\le\min\{D(x,s),2M(x)\}.
\end{equation}
Moreover,
\[
 \partial_sF
 =
 f'(D/M)\,p\,h(W+s)^{p-1}\ge0,
\]
so \(F\) is nondecreasing in \(s\).
For purposes of integration, set \(F(0,s)=0\); the value at the
single point \(0\) does not affect any potential.

\noindent
\textit{An integrable majorant and an invariant interval.}
Define
\[
 g_i(x)
 =
 \mathbf1_{B_{\rho_i}(a_i)}(x)
 \min\{M_i,b_i(x)^{p-1}\}.
\]
We claim that
\begin{equation}\label{eq:effective-bound}
 F(x,s)\le C_0q(x)^p+C_1\sum_i g_i(x), 
 \quad 0\le s\le q(x).
\end{equation} 
On \(B_{\rho_i}(a_i)\), put
\[
 t=s+\sum_{j\ne i}b_j.
\]
Then \(0\le t\le2q\le2\), and \(h=1\), so
\begin{align*}
 D(x,s)
 &=(b_i+t)^p-b_i^p-\sum_{j\ne i}b_j^p\\
 &\le a_p(b_i^{p-1}t+t^p)\\
 &\le2a_pb_i^{p-1}+2^pa_pq^p.
\end{align*}
On the same ball,
\[
 F(x,s)\le2M(x)\le2L_0q^p+2M_i.
\]
Combining these two bounds gives
\[
 F(x,s)
 \le C_0q^p+C_1\min\{M_i,b_i^{p-1}\}.
\]
Outside all the balls \(B_{\rho_i}(a_i)\), we have \(W\le q\),
and hence
\[
 F(x,s)\le D(x,s)\le2^ph^*q^p.
\]
Thus \eqref{eq:effective-bound} holds.

The weighted estimate \eqref{eq:weighted} now yields, for every
measurable \(s\) with \(0\le s\le q\),
\begin{align}
 \I_{2m}\bigl(F(\cdot,s(\cdot))\bigr)
 &\le
 C_0\I_{2m}(q^p)
 +C_1\I_{2m}\left(\sum_i g_i\right)\notag\\
 &\le
 \left(
 C_0\tau^{p-1}
 +\frac{C_1C_{\mathrm w}\beta}{\tau}
 \right)q
 \le\frac12q.
 \label{eq:invariance}
\end{align}
Also,
\begin{equation}\label{eq:integrable-majorant}
 q^p+\sum_i g_i\in L^1(\R^n).
\end{equation}
Indeed, \(3p=4m+3>n\), so \(q^p\in L^1\), and
\eqref{eq:density-sum-L1} handles the sum.

\noindent
\textit{Monotone iteration.}
Define
\[
 z_0=0,
 \quad
 z_{\ell+1}=\I_{2m}\bigl(F(\cdot,z_\ell)\bigr).
\]
Monotonicity of \(F\) and \eqref{eq:invariance} give
\[
 0\le z_0\le z_1\le\cdots\le q.
\]
Let \(z=\lim_{\ell\to\infty}z_\ell\).
By monotone convergence and continuity of \(F\) in \(s\),
\begin{equation}\label{eq:fixed-point}
 z=\I_{2m}\bigl(F(\cdot,z)\bigr),
 \quad
 0\le z\le q.
\end{equation}
Set
\[
 G=F(\cdot,z).
\]
The majorant above gives \(G\in L^1(\R^n)\), while
\[
 0\le G\le2M
\]
shows that \(G\) is locally bounded in \(\Om\). The potential identities imply
\[
 (-\Delta)^m z=G
\]
in distributions. The local potential regularity gives
\(z\in C^1_{\mathrm{loc}}(\Om)\).
Since \(F\) is locally \(C^1\), the composition
\(G=F(\cdot,z)\) is locally \(C^1\), hence locally H\"{o}lder
continuous.
Local Schauder regularity for \((-\Delta)^m\) therefore yields 
$z\in C^{2m,\alpha}_{\mathrm{loc}}(\Om)$ for some \(0<\alpha<1\) and 
\begin{equation}\label{eq:z-regularity} 
 (-\Delta)^m z=F(x,z)
 \quad\text{pointwise in }\Om.
\end{equation} 
Define
\begin{equation}\label{eq:vK-definition}
 v=W+z 
 \quad \text{and} \quad  
 \mathcal K=\frac{S+F(x,z)}{v^p}
~~ \text{on }\Om.
\end{equation}  
Then  
\[
 v>0,
 \quad
 \mathcal K>0,
 \quad
 \mathcal K\in C^1(\Om),
 \quad
 (-\Delta)^m v=\mathcal K v^p.
\]

\medskip
\noindent
\textbf{Step 6. Localize the coefficient defect and extend it across the origin.} 
Define
\begin{equation}\label{eq:defect-definition}
 d=h-\mathcal K
 =
 \frac{D(x,z)-F(x,z)}{v^p}
 \ge0
 \quad\text{on }\Om.
\end{equation}

\noindent
\textit{Localization.}
Outside the union of the inner balls
\(B_{\rho_i/4}(a_i)\), we have \(W,z\le q\).
Consequently,
\[
 D(x,z)\le h^*(2q)^p\le M_0\le M.
\]
Since \(f(s)=s\) for \(0\le s\le1\), it follows that
\begin{equation}\label{eq:defect-support}
 d=0
 \quad\text{on } \Om\setminus\bigcup_iB_{\rho_i/4}(a_i).
\end{equation}
Thus, every nonzero defect lies strictly inside a region where
the corresponding cutoff is identically one. 

\noindent
\textit{Uniform estimates on the cores.}
For each \(i\), set
\[
 C_i=B_{\rho_i/2}(a_i),
 \quad
 r_i=\sum_{j\ne i}b_j,
 \quad
 E_i=\sum_{j\ne i}b_j^p.
\]
By \eqref{eq:other-bubbles},
\[
 0\le r_i\le q,
 \quad
 |\nabla r_i|\le1 ~~ \text{on }C_i.
\]
Also,
\[
 0\le E_i\le r_i^p\le1.
\]
Since each \(b_j\le q\le1\) there for \(j\ne i\),
\[
 |\nabla E_i|
 \le p\sum_{j\ne i}b_j^{p-1}|\nabla b_j|
 \le p.
\] 
On \(B_{\rho_i}(a_i)\), the other cutoff supports are absent,
so
\[
 G\le2M\le2(M_0+M_i).
\]
On \(C_i\), we have
\[
 M=M_0+M_i,
 \qquad
 D(x,z)=(b_i+z+r_i)^p-b_i^p-E_i.
\]
All the hypotheses used in Step~3 are therefore satisfied.
The estimate \eqref{eq:local-defect-estimate} gives
\begin{equation}\label{eq:core-estimates}
 \norm{d}_{L^\infty(C_i)}
 \le C_{\mathrm d}\lambda_i 
 \quad \text{and}  \quad 
 \norm{\nabla d}_{L^\infty(C_i)}
 \le C_{\mathrm d}\lambda_i^{1/6}.
\end{equation}
No derivative of \(\chi_i\) enters these estimates:
this follows from the localization
\eqref{eq:defect-support}, rather than from any bound on
\(\nabla\chi_i\).

\noindent
\textit{Extension across the accumulation point.}
Let \(d_i\) be the zero extension to \(\R^n\) of \(d|_{C_i}\).
By \eqref{eq:defect-support}, \(d\) vanishes on an open annulus
separating its possible support from \(\partial C_i\).
Thus
\[
 d_i\in C_c^1(\R^n),
 \quad
 \supp d_i\subset\overline{B_{\rho_i/4}(a_i)}.
\]
These supports are pairwise disjoint.

For integers \(J\le L\), disjointness and
\eqref{eq:core-estimates} imply
\begin{align*}
 \norm{\sum_{i=J}^L d_i}_{C^1(\R^n)}
 &\le
 C_{\mathrm d}\sup_{i\ge J}\lambda_i
 +
 C_{\mathrm d}\sup_{i\ge J}\lambda_i^{1/6}.
\end{align*}
Since \(\lambda_i\to0\), the series \(\sum_i d_i\) converges
in the global \(C^1\) norm.
Its sum agrees with \(d\) on \(\Om\).
Every finite partial sum vanishes in a neighborhood of \(0\),
so the extension satisfies
\begin{equation}\label{eq:d-origin}
 d\in C^1(\R^n),
 \quad
 d(0)=0,
 \quad
 \nabla d(0)=0.
\end{equation}
Moreover, 
\[
 \norm{d}_{C^1(\R^n)}
 \le
 C_{\mathrm d}
 \left(
 \sup_i\lambda_i+\sup_i\lambda_i^{1/6}
 \right)
 \le C_{\mathrm d}(\Lambda+\Lambda^{1/6})
 <\eta.
\] 
Define on all of \(\R^n\)
\[
 \mathcal K=h-d.
\]
This agrees with \eqref{eq:vK-definition} on \(\Om\), where
it is positive.
At the origin,
\[
 \mathcal K(0)=1>0,
 \quad
 \nabla\mathcal K(0)=0.
\]
Therefore
\[
 \mathcal K\in C^1(\R^n),
 \quad
 \norm{\mathcal K-h}_{C^1(\R^n)}<\eta.
\]
All defect supports lie in \(B_\delta\), so
\[
 \mathcal K=h
 \quad\text{on }\R^n\setminus B_\delta.
\]
This proves the coefficient requirements in
\eqref{eq:normalized-goal}.

\medskip
\noindent
\textbf{Step 7. Verify the remaining properties and restore the normalization.}

\noindent 
\textit{Large peaks.} For \(i>N\), the choice of scales gives
\[
 v(a_i)\ge b_i(a_i)
 \ge i\bigl(1+\varphi(|a_i|)\bigr).
\]
Since \(a_i\to0\),
\[
 \limsup_{x\to0}v(x)=\infty 
 \quad \text{and} \quad 
 \limsup_{x\to0}\frac{v(x)}{\varphi(|x|)}=\infty.
\]

\noindent
\textit{Decay at infinity.}
All centers lie in \(B_1\).
Hence, for \(|x|\ge2\),
\[
 W(x)\le C|x|^{-3}\sum_i\lambda_i^{3/2}.
\]
The sum is finite by \eqref{eq:budget}.
Since \(z\le q=O(|x|^{-3})\), we obtain
\[
 v(x)=O(|x|^{-3}) \quad\text{as }|x|\to\infty.
\]

\noindent
\textit{Lower-order positivity.}
Suppose \(m\ge2\).
Since \(G\ge0\), \(G\in L^1(\R^n)\), and \(G\) is locally bounded
in \(\Om\), the potential identities and the regularity of \(z\)
give
\[
 (-\Delta)^jz=\I_{2m-2j}G\ge0
 \quad\text{in }\Om,
 \quad 1\le j<m.
\]
These potentials are finite at every point of \(\Om\):
the kernels are locally integrable, the density is locally
bounded near the point, and it is globally integrable. Using \eqref{eq:bubble-sign} and local convergence of the bubble
series with derivatives, we conclude that
\[
 (-\Delta)^jv
 =
 \sum_i(-\Delta)^j b_i+\I_{2m-2j}G
 >0
 \quad\text{in }\Om,
 \quad 1\le j<m.
\]

\noindent
\textit{Return to the original coefficient.} Set
\[
 K=c\mathcal K 
 \quad \text{and} \quad  
 u=c^{-1/(p-1)}v.
\]
Then
\[
 (-\Delta)^m u
 =
 c^{-1/(p-1)}\mathcal K v^p
 =
 Ku^p.
\]
Moreover,
\[
 K(0)=c=k(0),
 \quad
 \nabla K(0)=0,
\]
and
\begin{align*}
 \norm{K-k}_{C^1(\R^n)}
 &\le
 c\norm{\mathcal K-h}_{C^1(\R^n)}
 +
 c\norm{h-h_0}_{C^1(\R^n)}\\
 &<2c\eta
 =\varepsilon.
\end{align*}
Since \(\mathcal K=h\) outside \(B_\delta\) and \(h=h_0\)
outside \(B_{2\delta}\),
\[
 K=k
 \quad\text{on }\R^n\setminus B_{2\delta}.
\]
In particular, \(K(x)=k(x)\) for \(|x|\ge\varepsilon\).

Multiplication by the fixed positive number \(c^{-1/(p-1)}\)
preserves both limsup conclusions, the decay estimate, and all
strict sign conditions. This completes the proof of Theorem \ref{thm:larg}. 
\end{proof}

\noindent{\bf Acknowledgments.} The research of X. Du is supported by NSFC (No. 12501146). The research of H. Yang is supported by NSFC (No. 12671139 and No. 12301140). The authors used AI-assisted tools, principally ChatGPT/Codex, for brainstorming and manuscript editing. AI output was not treated as a mathematical authority. The authors independently worked and verified all theorem statements, proofs, calculations, constants, citations, and final prose, and take full responsibility for the contents of the paper.

\noindent Xusheng Du

\noindent School of Mathematical Sciences \\
Shenzhen University, Shenzhen 518061, China \\[1mm]
Email: \textsf{xushengdu@szu.edu.cn} 

\bigskip 

\noindent Hui Yang

\noindent School of Mathematical Sciences \\
Shanghai Jiao Tong University, Shanghai 200240, China \\[1mm]
Email: \textsf{hui-yang@sjtu.edu.cn}

\bigskip 

\noindent Ronghao Yang

\noindent School of Mathematical Sciences \\
Shanghai Jiao Tong University, Shanghai 200240, China \\[1mm]
Email: \textsf{ylqfyrh5218@sjtu.edu.cn}

\end{document}